\pdfoutput=1
\documentclass[11pt,reqno]{amsart}
\usepackage[T1]{fontenc}
\usepackage{lmodern}
\usepackage[letterpaper,textwidth=5.5in,textheight=8.5in,centering,
  headheight=12pt,headsep=17pt]{geometry}
\usepackage{microtype}
\usepackage{amssymb,tikz}
\usetikzlibrary{arrows.meta,decorations.markings}
\usepackage[hidelinks,pdfusetitle]{hyperref}
\usepackage[figure]{hypcap}

\newtheorem{proposition}{Proposition}[section]
\newtheorem{lemma}[proposition]{Lemma}
\newtheorem{theorem}[proposition]{Theorem}
\newtheorem{corollary}[proposition]{Corollary}
\theoremstyle{remark}
\newtheorem*{remark}{Remark}
\numberwithin{equation}{section}
\newcommand{\Z}{\mathbb Z}
\DeclareMathOperator{\Mod}{Mod}

\title[Correction terms of Torelli surgeries in genus two]{%
  Correction terms of\texorpdfstring{\\}{ }Torelli surgeries in genus two}
\author{Haoyang Yu}
\address{School of Mathematical Sciences, Peking University, Beijing, China}
\email{haoyangyu@stu.pku.edu.cn}
\date{}

\begin{document}
\begin{abstract}
We realize Torelli surgeries supported on a fixed four-holed sphere in a
genus-two Heegaard surface of $S^3$ as $+1$ surgeries on rational knots.
For a supported Torelli class, the Heegaard Floer correction terms of the
Torelli surgeries along its powers are bounded exactly when the knots
associated to the class and its square have equal signatures. Otherwise
the correction terms vanish in one direction and decrease linearly, with
error at most two, in the other. This yields a cyclic counterexample to
the boundedness conjecture of Afton, Kuzbary, and Lidman. The minimum
number of supported separating twists needed to realize the correction
term $-2m$ is $2m-1$ for $m\ge1$. In genus four we construct a
cyclic subgroup of the Johnson kernel on which the correction term is an
isomorphism onto $2\mathbb{Z}$, answering a question of Afton, Kuzbary, and
Lidman.
\end{abstract}
\maketitle

\section{Introduction}\label{sec:introduction}

Let \(S\) be a closed connected oriented surface embedded in an oriented
integral homology sphere \(Y\). Its Torelli group \(\mathcal I(S)\) consists
of the mapping classes acting trivially on \(H_1(S;\Z)\). For
\(\eta\in\mathcal I(S)\), cutting \(Y\) along \(S\) and identifying \(p\)
on the copy oriented as \(-S\) with \(\eta(p)\) on the copy oriented as
\(S\) gives another integral homology sphere \(Y_{S,\eta}\). We study its
Heegaard Floer correction term \(d(Y_{S,\eta})\), normalized by
\(d(S^3)=0\)~\cite{OSabs}.

Afton, Kuzbary, and Lidman proved that, for any fixed finite set
\(\mathcal A=\{\psi_1,\ldots,\psi_k\}\) of separating Dehn twists and
bounding pair maps and any fixed \(q\), the correction terms
\(d(Y_{S,\eta})\) are uniformly bounded as \(\eta\) ranges over products
\(\psi_{i_1}^{n_1}\cdots\psi_{i_r}^{n_r}\) with \(r\le q\)
\cite[Theorem~1.9]{AKL}. The exponents \(n_j\) are arbitrary integers,
and the indices \(i_j\) may repeat. They conjectured that for every
abelian subgroup \(H\subset\mathcal I(S)\), the set
\(\{d(Y_{S,\eta})\mid\eta\in H\}\) is bounded
\cite[Conjecture~1.10]{AKL}. We determine when this boundedness holds for
cyclic subgroups supported on a particular four-holed sphere in a
genus-two Heegaard surface.

Fix the Heegaard surface \(S\subset S^3\) and the marked copy
\(P_0\subset S\) of the four-holed sphere \(P\) constructed in
Section~\ref{sec:surgery}. A boundary-fixing mapping class
\(f\in\Mod(P,\partial P)\) extends by the identity outside \(P_0\) to
\(\bar f\in\Mod(S)\). We also
identify \(P\) with the complement of the four endpoint disks in the
boundary of the ball containing the vertical tangle \([\infty]\).
Applying \(f\) to this tangle and taking its
numerator closure gives a rational knot \(K_f\). Write
\(\sigma_f=\sigma(K_f)\), with the right-handed trefoil of signature
\(-2\).

When \(\bar f\in\mathcal I(S)\), we show that
\((S^3)_{S,\bar f}\cong S^3_{+1}(K_f)\) (Proposition~\ref{prop:surgery}).
Since \(K_f\) is alternating, the surgery formula of Ozsv\'ath and
Szab\'o~\cite[Corollary~1.5]{OS} gives
\(d\bigl((S^3)_{S,\bar f}\bigr)=2\min\{0,\lfloor\sigma_f/4\rfloor\}\).
By Proposition~\ref{prop:signature-powers}, the signatures
\(\sigma_{f^n}\), \(n\ge1\), form an arithmetic progression.
Denote its common difference by \(s(f)\).

\begin{theorem}\label{thm:intro-orbits}
For every \(f\in\Mod(P,\partial P)\) with \(\bar f\in\mathcal I(S)\), let
\(Y_n=(S^3)_{S,\bar f^{\,n}}\). Then
\[
 \left|d(Y_n)-\min\{0,ns(f)/2\}\right|\le 2
 \qquad(n\in\Z).
\]
The correction terms are bounded if and only if \(s(f)=0\), in which
case \(d(Y_n)\) is constant on each of the two rays \(n\ge1\) and
\(n\le-1\). If \(ns(f)>0\), then \(d(Y_n)=0\).
\end{theorem}

The exact formulas for positive and negative powers appear in
Theorem~\ref{thm:cyclic-corrections}. To obtain a counterexample to
Conjecture~1.10 of~\cite{AKL}, let \(A=T_a^{-1}\) and \(B=T_b^{-1}\) for the curves
\(a,b\subset P\) in Figure~\ref{fig:bridge}, and set
\(F=A^{-1}B^{-1}AB^{-1}\).

\begin{corollary}\label{cor:intro-counterexample}
The class \(\phi=\bar F^2\in\mathcal I(S)\) is the square of a product of
two negative separating twists. For every \(n\ge1\),
\[
 \begin{aligned}
 d\bigl((S^3)_{S,\phi^n}\bigr)&=-2n,\\
 d\bigl((S^3)_{S,\phi^{-n}}\bigr)&=0.
 \end{aligned}
\]
\end{corollary}

Genus two is the smallest possible genus for this counterexample, since
the Torelli groups of the sphere and the torus are trivial.

For \(m\ge1\), how many separating twists supported on \(P_0\) are needed
to realize the correction term \(-2m\)? For a product \(\eta\) of \(r\)
separating twists of either sign on \(S\), the word-length
bound~\cite[Theorem~1.1]{AKL} gives
\(\lvert d((S^3)_{S,\eta})\rvert\le2r\), so at least \(m\) twists are
needed. For twists supported on \(P_0\), Theorem~\ref{thm:sharp-twist-bounds}
gives the exact minimum \(2m-1\).

Afton, Kuzbary, and Lidman also asked whether the correction term
restricts to a group homomorphism on a subgroup of the Johnson kernel
\(\mathcal K_g\), the group generated by separating twists on a closed
genus-\(g\) surface \cite[Remark~1.14]{AKL}. The zero homomorphism
occurs for trivial reasons: for a Heegaard surface in \(S^3\), a twist
about a separating curve that bounds a disk in one handlebody extends
over that handlebody, so regluing by any of its powers returns \(S^3\).
A nonzero homomorphism has unbounded image in \(\Z\), so it needs
unbounded correction terms such as those in
Corollary~\ref{cor:intro-counterexample}. Taking the connected sum of
that splitting with its mirror turns the two rays of
Corollary~\ref{cor:intro-counterexample} into an infinite cyclic
subgroup on which the correction term is an injective homomorphism.

\begin{corollary}\label{cor:intro-homomorphism}
There exist a genus-four Heegaard surface \(\Sigma\subset S^3\) and a
class \(\Phi\in\mathcal K_4\) such that
\[
 d\bigl((S^3)_{\Sigma,\Phi^n}\bigr)=-2n\qquad(n\in\Z).
\]
Thus the correction term maps \(\langle\Phi\rangle\) isomorphically
onto \(2\Z\).
\end{corollary}

\subsection*{Organization}
In Section~\ref{sec:surgery} we prove Proposition~\ref{prop:surgery} by
tracking the meridian and preferred longitude of \(K_f\).
Section~\ref{sec:subgroup} determines which \(f\) have Torelli extension
and gives a free basis for the supported subgroup. In
Section~\ref{sec:signatures} we read the signatures from a word for \(f\)
and its cyclic reduction, proving Theorem~\ref{thm:intro-orbits} and
Corollary~\ref{cor:intro-counterexample}.

Section~\ref{sec:sharp-bounds} proves the sharp twist bounds of
Theorem~\ref{thm:sharp-twist-bounds}.
Section~\ref{sec:homomorphism} proves Corollary~\ref{cor:intro-homomorphism}
and concludes with the local connected-sum construction in an arbitrary
integral homology sphere.

\subsection*{Acknowledgment}
I thank Jiajun Wang for helpful discussions and comments on the draft,
and Fan Ye for suggestions on the organization of the manuscript.

\begin{samepage}
\subsection*{AI Declaration}
Building on a genus-five construction proposed by GPT-6 Pro, OpenAI
Codex (GPT-6 Astra) developed the explicit genus-two counterexample in
Corollary~\ref{cor:intro-counterexample}. Starting from this example,
I developed the general argument for computing the correction terms
of all powers of any Torelli class supported on \(P_0\)
(Theorems~\ref{thm:intro-orbits} and~\ref{thm:cyclic-corrections}).
I also proved the sharp bounds for products of supported separating twists
in Theorem~\ref{thm:sharp-twist-bounds}.

Codex suggested the connected-sum construction in
Corollary~\ref{cor:intro-homomorphism} and gave the recursion in the
remark on the Johnson filtration. It also helped check conventions,
draw the figures in TikZ, and revise parts of the exposition.
Anthropic Claude helped polish the prose.
I take responsibility for the paper.\par
\end{samepage}

\section{Torelli surgery along a fixed Heegaard surface}\label{sec:surgery}

We realize a family of Torelli surgeries along a fixed genus-two Heegaard
surface in \(S^3\) as \(+1\) surgeries on rational knots
(Proposition~\ref{prop:surgery}). Since these knots are alternating,
their signatures determine the correction terms of the surgered manifolds.

Both descriptions start with a mapping class \(f\) of a four-holed sphere.
After capping its boundary circles by endpoint disks, we apply \(f\) to
the vertical tangle and take the numerator closure to obtain the knot
\(K_f\). Joining the same circles in pairs by annuli gives a genus-two
surface on which \(f\) extends by the identity to \(\bar f\).

The construction uses a single filling slope on a
reference torus. To see why this slope gives \(+1\) surgery on each \(K_f\)
for which \(\bar f\) is Torelli, we track the meridian and preferred longitude
under the boundary marking (Lemma~\ref{lem:longitude}).

\subsection{The marked bridge sphere}\label{subsec:marked-bridge-sphere}
\begin{figure}[htbp]
\centering
\begin{tikzpicture}[line cap=round,line join=round,
    every node/.style={font=\small},
    ball/.style={line width=.35pt}, strand/.style={line width=.85pt},
    number/.style={font=\scriptsize,inner sep=1pt}]
  \begin{scope}
    \draw[ball] (0,0) circle (1);
    \draw[strand] (-.707,.707) .. controls (-.29,.34) and (-.29,-.34) .. (-.707,-.707);
    \draw[strand] (.707,.707) .. controls (.29,.34) and (.29,-.34) .. (.707,-.707);
    \node at (0,-1.48) {\([\infty]\) in \(B_\infty\)};
  \end{scope}
  \begin{scope}[xshift=3.05cm]
    \draw[ball] (0,0) circle (1);
    \draw[strand] (-.707,.707) .. controls (-.34,.29) and (.34,.29) .. (.707,.707);
    \draw[strand] (-.707,-.707) .. controls (-.34,-.29) and (.34,-.29) .. (.707,-.707);
    \node at (0,-1.48) {\([0]\) in \(B_0\)};
  \end{scope}
  \foreach \trans in {0,3.05}{
    \begin{scope}[xshift=\trans cm]
      \foreach \x/\y/\n in {-1/1/1,1/1/2,1/-1/3,-1/-1/4}{
        \fill (.707*\x,.707*\y) circle (1.25pt);
        \node[number] at (.90*\x,.90*\y) {\n};
      }
    \end{scope}
  }
  \begin{scope}[xshift=6.42cm]
    \draw[strand,rounded corners=8pt] (-1.09,-1.02) rectangle (-.21,1.06);
    \draw[strand,dash pattern=on 3pt off 2pt,rounded corners=8pt]
      (-.99,.24) rectangle (1.06,.95);
    \foreach \x/\y/\n in {-1/1/1,1/1/2,1/-1/3,-1/-1/4}{
      \draw[ball] (.65*\x,.60*\y) circle (.18);
      \node[number] at (.65*\x,.60*\y) {\n};
    }
    \node[left] at (-1.09,-.18) {\(a\)};
    \node[right] at (1.06,.60) {\(b\)};
    \node at (0,-1.48) {\(P\)};
  \end{scope}
  \begin{scope}[xshift=9.72cm]
    \draw[strand] (-.46,.40) .. controls (-.46,1.10) and (.46,1.10) .. (.46,.40);
    \draw[strand] (-.46,-.40) .. controls (-.46,-1.10) and (.46,-1.10) .. (.46,-.40);
    \draw[ball] (-.71,-.40) rectangle (.71,.40);
    \node at (0,0) {\(r\)};
    \node at (0,-1.48) {\(N(r)\)};
  \end{scope}
\end{tikzpicture}
\caption{In the common marking \(a\) encloses endpoints \(1,4\) and \(b\)
encloses \(1,2\). At right is the numerator closure \(N(r)\).}
\label{fig:bridge}
\end{figure}
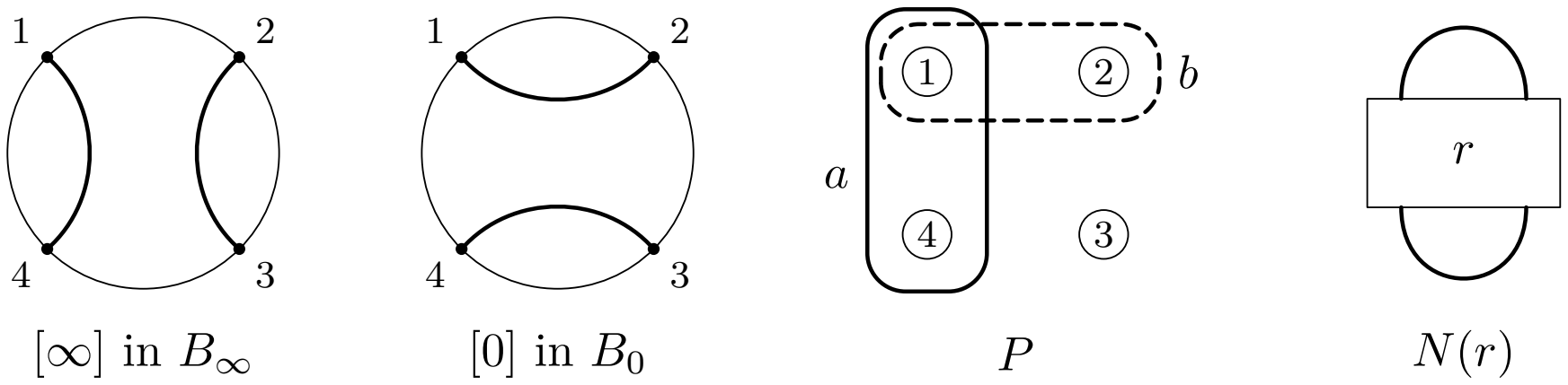

Let \(B_\infty\) and \(B_0\) be 3-balls containing the vertical tangle
\([\infty]\) and the horizontal tangle \([0]\), respectively
(Figure~\ref{fig:bridge}, first two panels). Each tangle consists of
two boundary-parallel arcs, which we call caps.

We mark both boundary spheres by \(P\), a sphere with four open disks
removed. For \(i\in\{0,\infty\}\), choose a marking \(\iota_i:P\to\partial B_i\) onto the complement of
small disks around the cap endpoints. Choose the markings so that
\(\iota_\infty(p)\sim\iota_0(p)\), together with the matching of the
four disks, gives the usual numerator closure. This base identification
reverses the boundary orientations. We orient \(P\) using
\(\iota_\infty\) and number its boundary circles
\(\delta_1,\ldots,\delta_4\) (Figure~\ref{fig:bridge}, third panel).

We use Conway fractions \(r\in\mathbb Q\cup\{\infty\}\) as in Kauffman
and Lambropoulou~\cite{KL}, computed in the marking \(\iota_\infty\) and
normalized so that the over-strand of \([1]\) runs from northwest to
southeast. By Conway's classification, the fraction determines a
rational tangle up to isotopy fixing the endpoints. Closing a tangle of
fraction \(r\) with \([0]\) gives the numerator closure \(N(r)\)
(Figure~\ref{fig:bridge}, fourth panel). For example, \(N(\infty)\) is
the unknot.

Mapping classes of \(P\) act on fractions as follows. Write
\(\Mod(P,\partial P)\) for the orientation-preserving mapping class group
relative to the boundary, and represent \(f\in\Mod(P,\partial P)\) by a
map fixing boundary collars. Extend \(\iota_\infty f\iota_\infty^{-1}\)
by the identity over the four endpoint disks and then over \(B_\infty\).
By Alexander's trick this extension is unique up to isotopy relative to
the boundary, and a boundary isotopy extends over the ball. Applying it
to a rational tangle of fraction \(r\) in \(B_\infty\) gives another
rational tangle. We write \(f(r)\) for its fraction, read in the original
marking \(\iota_\infty\).

Next we fix two twists. In the capped marked sphere, take the straight
arcs joining endpoints \(1,4\) and \(1,2\), and let \(a\) and \(b\) be
the boundaries of small regular neighborhoods of these arcs together
with their endpoint disks. In \(P\), the curves \(a,\delta_1,\delta_4\)
bound a pair of pants, as do \(b,\delta_1,\delta_2\). With the Dehn twist
convention of Farb and Margalit~\cite[\S3.1.1]{FM}, set
\[
 A=T_a^{-1},\qquad B=T_b^{-1}.
\]

\begin{figure}[htbp]
\centering
\begin{tikzpicture}[line cap=round, line join=round,
    strand/.style={line width=.85pt},
    every node/.style={font=\small},
    endpoint/.style={font=\scriptsize,inner sep=2pt},
    pics/half twist/.style={code={
      \draw[strand] (0,-.3) .. controls (.36,-.3) and (.54,.3) .. (.9,.3);
      \draw[strand,preaction={draw=white,line width=4pt,line cap=butt}]
        (0,.3) .. controls (.36,.3) and (.54,-.3) .. (.9,-.3);
    }}]
  \foreach \level in {0,-1.85}{
    \begin{scope}[yshift=\level cm]
      \foreach \y in {-.3,.3}
        \draw[strand] (0,\y) -- (3.65,\y);
      \begin{scope}[xshift=5.95cm]
        \foreach \y in {-.3,.3}{
          \draw[strand] (0,\y) -- (.2,\y);
          \draw[strand] (2,\y) -- (3.65,\y);
        }
        \pic at (.2,0) {half twist};
        \pic at (1.1,0) {half twist};
      \end{scope}
      \foreach \x in {0,3.65,5.95,9.6}{
        \fill (\x,.3) circle (1.1pt);
        \fill (\x,-.3) circle (1.1pt);
      }
    \end{scope}
  }
  \foreach \shift in {0,5.95}{
    \begin{scope}[xshift=\shift cm]
      \draw[fill=white,line width=.45pt] (2.17,-.47) rectangle (3.12,.47);
      \node at (2.645,0) {\(r\)};
      \node[endpoint,above] at (0,.3) {\(1\)};
      \node[endpoint,above] at (3.65,.3) {\(2\)};
      \node[endpoint,below] at (3.65,-.3) {\(3\)};
      \node[endpoint,below] at (0,-.3) {\(4\)};
    \end{scope}
  }
  \draw[->] (4.08,0) -- node[above] {\(A=T_a^{-1}\)} (5.52,0);
  \draw[->] (4.08,-1.85) -- node[above] {\(A\)} (5.52,-1.85);
  \node at (1.825,-.78) {fraction \(r\)};
  \node at (7.775,-.78) {fraction \(r+2\)};
  \node at (1.825,-2.47) {\([0]\)};
  \node at (7.775,-2.47) {\([2]\)};
\end{tikzpicture}
\caption{The action of \(A\) on the strands adjacent to endpoints \(1,4\).
The two boxes contain the same tangle. At each new crossing the strand
from northwest to southeast passes over. The lower row shows the
case \(r=0\).}
\label{fig:A-twist}
\end{figure}
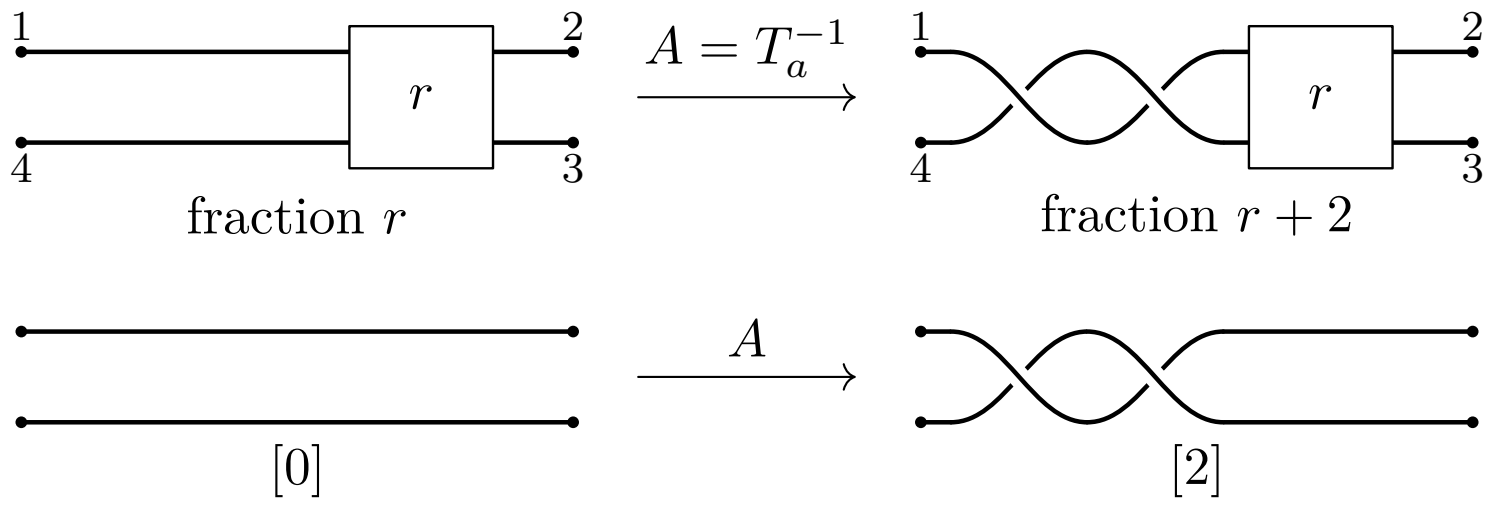

We now compute their actions on fractions. Viewed from outside
\(B_\infty\), \(A\) is the square of the counterclockwise half twist
about the left pair. Each half twist inserts a \([1]\) crossing on the
left (Figure~\ref{fig:A-twist}), so \(A\) adds two to the fraction. For
\(B\), let \(R\) be the quarter-turn of the marked sphere taking \(a\) to
\(b\). Then \(RT_a^{-1}R^{-1}=T_b^{-1}\), so \(B=RAR^{-1}\). Both
\(R\) and \(R^{-1}\) act on fractions by \(r\mapsto-1/r\). Hence
\begin{equation}\label{eq:twist-actions}
 A(r)=r+2,\qquad
 B(r)=R\bigl(A(R^{-1}(r))\bigr)=-\frac{1}{-1/r+2}=\frac{r}{1-2r}.
\end{equation}

For \(f\in\Mod(P,\partial P)\), let \(K_f=N(f(\infty))\).
The extension of \(f\) fixes the four endpoints, so the image of
\([\infty]\) still pairs \(1\) with \(4\) and \(2\) with \(3\).
The closing arcs pair \(1\) with \(2\) and \(3\) with \(4\).
Together the four arcs form the single circuit \(1,4,3,2,1\), so
\(K_f\) is a knot. For the identity map, \(K_{\mathrm{id}}=N(\infty)\)
is the unknot.

\subsection{The peripheral marking of the knot exterior}
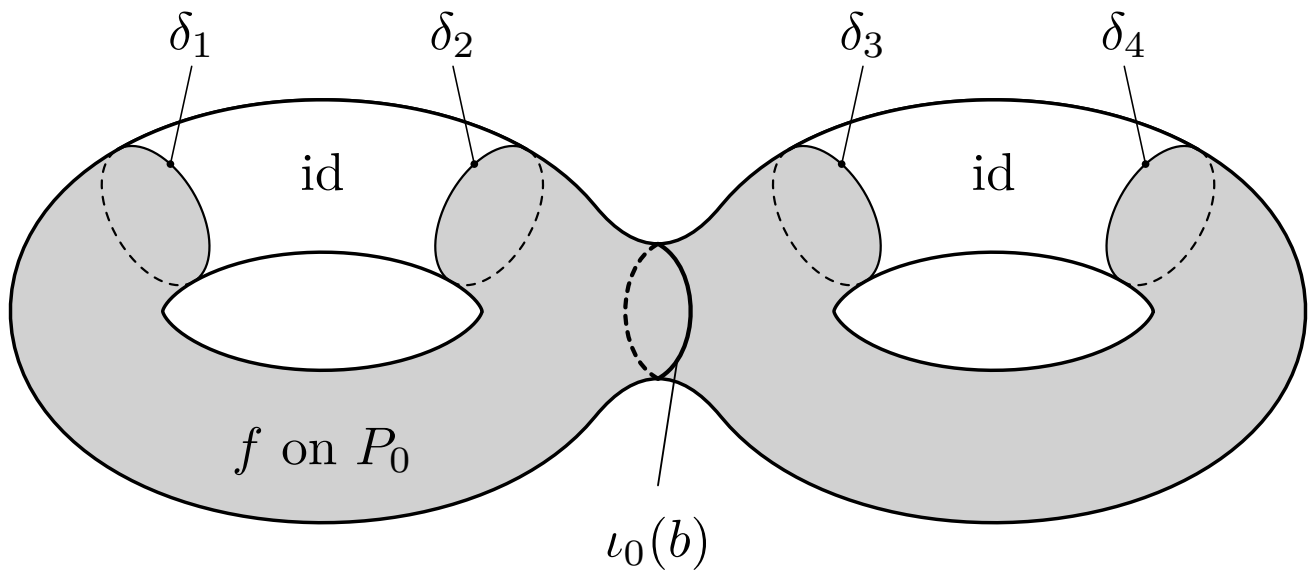
\begin{figure}[htbp]
\centering
\begin{tikzpicture}[scale=1.2,line cap=round,line join=round,
  every node/.style={font=\small},
  surface/.style={line width=.65pt}, seam/.style={line width=.42pt},
  hidden/.style={dash pattern=on 1.5pt off 1.6pt},
  declare function={
    den(\t)=sqrt(sin(35)^2+cos(35)^2*sin(\t)^2);
    ox(\t)=(1.3+.42*sin(35)/den(\t))*cos(\t);
    oy(\t)=1.3*sin(35)*sin(\t)+.42*sin(\t)/den(\t);
    ix(\t)=(1.3-.42*sin(35)/den(\t))*cos(\t);
    iy(\t)=1.3*sin(35)*sin(\t)-.42*sin(\t)/den(\t);
    sx(\u,\v)=(1.3+.42*cos(\v))*cos(\u);
    sy(\u,\v)=(1.3+.42*cos(\v))*sin(35)*sin(\u)+.42*cos(35)*sin(\v);
  }]
  \draw[surface,fill=black!18] plot[variable=\t,domain=25:335,samples=100]
    ({-1.85+ox(\t)},{oy(\t)})
    .. controls (-.12,-.302192) and (.12,-.302192) .. ({1.85+ox(205)},{oy(205)})
    -- plot[variable=\t,domain=205:515,samples=100] ({1.85+ox(\t)},{oy(\t)})
    .. controls (.12,.302192) and (-.12,.302192) .. ({-1.85+ox(25)},{oy(25)})
    -- cycle;
  \pgfmathsetmacro{\vstart}{atan(cos(35)*sin(45)/sin(35))}
  \foreach \c/\leftindex/\rightindex in {-1.85/1/2,1.85/3/4}{
    \begin{scope}[xshift=\c cm]
      \fill[white] plot[variable=\t,domain=45:135,samples=40] ({ox(\t)},{oy(\t)})
        -- plot[variable=\t,domain=\vstart:\vstart+180,samples=40]
          ({sx(135,\t)},{sy(135,\t)})
        -- plot[variable=\t,domain=135:45,samples=40] ({ix(\t)},{iy(\t)})
        -- plot[variable=\t,domain=\vstart+180:\vstart,samples=40]
          ({sx(45,\t)},{sy(45,\t)}) -- cycle;
      \draw[surface] plot[variable=\t,domain=45:135,samples=40] ({ox(\t)},{oy(\t)});
      \draw[surface,fill=white] plot[variable=\t,domain=0:360,samples=100]
        ({ix(\t)},{iy(\t)}) -- cycle;
      \foreach \u/\idx/\labelx in {135/\leftindex/-.72,45/\rightindex/.72}{
        \draw[seam,hidden] plot[variable=\t,domain=\vstart+180:\vstart+360,samples=40]
          ({sx(\u,\t)},{sy(\u,\t)});
        \draw[seam] plot[variable=\t,domain=\vstart:\vstart+180,samples=40]
          ({sx(\u,\t)},{sy(\u,\t)});
        \coordinate (markedseam) at ({sx(\u,106)},{sy(\u,106)});
        \node[anchor=south,inner sep=1.5pt] (seamlabel)
          at (\labelx,1.35) {\(\delta_{\idx}\)};
        \draw[line width=.3pt] (seamlabel.south) -- (markedseam);
        \fill (markedseam) circle[radius=.6pt];
      }
      \node at (0,.77) {\(\mathrm{id}\)};
    \end{scope}
  }
  \pgfmathsetmacro{\neck}{0.25*oy(25)+0.75*0.302192}
  \draw[line width=0.8pt,hidden] (0,-\neck)
    .. controls (-0.24,-0.24) and (-0.24,0.24) .. (0,\neck);
  \draw[line width=0.8pt] (0,-\neck)
    .. controls (0.24,-0.24) and (0.24,0.24) .. (0,\neck)
    coordinate[pos=0.18] (bmark);
  \node at (-1.85,-.77) {\(f\) on \(P_0\)};
  \node[anchor=north] at (0,-1.02) {\(\iota_0(b)\)};
  \draw[line width=.35pt] (0,-.96) -- (bmark);
\end{tikzpicture}
\caption{The shaded four-holed sphere \(P_0\) and the two unshaded
annuli of \(U_0\) form \(S=\partial H_0\). Each label \(\delta_i\)
marks the boundary circle \(\iota_0(\delta_i)\) of \(P_0\). The curve \(\iota_0(b)\)
separates the handles.}
\label{fig:surface}
\end{figure}

For \(i\in\{0,\infty\}\), let \(H_i\) be the tangle exterior in \(B_i\),
obtained by removing disjoint open tubular neighborhoods of the two
caps. Its boundary is
\(P_i\cup U_i\), where \(P_i=\iota_i(P)\) and \(U_i\) consists of the
two annuli on the walls of the removed neighborhoods. Each \(H_i\) is a
genus-two handlebody. Give \(S=\partial H_0=P_0\cup U_0\) its boundary
orientation. As in Figure~\ref{fig:surface}, the annuli of \(U_0\) join \(\iota_0(\delta_1)\) to
\(\iota_0(\delta_2)\) and \(\iota_0(\delta_3)\) to \(\iota_0(\delta_4)\).

Let \(X_f=S^3\setminus\operatorname{int}\nu(K_f)\), where \(\nu(K_f)\)
is a closed tubular neighborhood of \(K_f\). Choose this neighborhood
by gluing the cap neighborhoods in \(B_0\) to the images of the cap
neighborhoods in \(B_\infty\) under the extension of \(f\). They meet
along the four endpoint disks on the bridge sphere. Removing their
interiors leaves \(P_0=\iota_0(P)\), with boundary circles
\(\iota_0(\delta_1),\ldots,\iota_0(\delta_4)\).
Cutting \(X_f\) along \(P_0\) gives \(H_0\) on one side and the
image of \(H_\infty\) under the extension of \(f\) on the other.

To glue these exteriors back together, take \(p\in P\). The extension
sends \(\iota_\infty(p)\) to \(\iota_\infty(f(p))\), which the base
identification matches with \(\iota_0(f(p))\). This gives an
orientation-preserving homeomorphism
\begin{equation}\label{eq:exterior}
 X_f\cong(H_\infty\sqcup H_0)\big/
 \bigl(\iota_\infty(p)\sim\iota_0(f(p)),\ p\in P\bigr).
\end{equation}

Next we mark the boundary of \(X_f\), which consists of the annular
walls of the four cap neighborhoods. Form a reference torus \(T\) by
joining the annuli in \(U_\infty\) and \(U_0\) along their end circles
by the base identification. Since \(f\) fixes \(\partial P\), the
quotient induces a marking \(\theta_f:T\to\partial X_f\) given in these
coordinates by the identity on each annulus. We orient \(T\) using
\(\theta_{\mathrm{id}}:T\to\partial X_{\mathrm{id}}\), and each
\(\theta_f\) preserves this orientation.

On \(S=P_0\cup U_0\), extend \(\iota_0 f\iota_0^{-1}\) by the identity
on \(U_0\) to obtain \(\bar f\in\Mod(S)\) (Figure~\ref{fig:surface}).
Write \(\mathcal I(S)\) for the Torelli group of \(S\).

\begin{lemma}\label{lem:longitude}
Orient \(K_{\mathrm{id}}\) and \(K_f\) by the same \(0\)-cap.
Let \(\mu,\lambda\) be the positive meridian and oriented preferred
longitude of \(K_{\mathrm{id}}\), viewed on \(T\) via \(\theta_{\mathrm{id}}\).
If \(\bar f\in\mathcal I(S)\), then \(\theta_f(\mu)\) and
\(\theta_f(\lambda)\) are the positive meridian and oriented preferred
longitude of \(K_f\).
\end{lemma}

\begin{proof}
The oriented core of the annulus about the chosen \(0\)-cap is a positive
meridian in both exteriors, and \(\theta_f\) identifies these cores.

Since \(K_{\mathrm{id}}\) is the unknot, its preferred longitude \(\lambda\)
bounds an oriented disk \(D\subset X_{\mathrm{id}}\). Choose \(D\)
transverse to \(P\) (Figure~\ref{fig:longitude-cut}).
Write \(D_i\) for the part of \(D\) in \(H_i\) and \(\gamma_i\) for the
part of \(\lambda\) in \(U_i\). Orient the intersection chain \(\alpha=D\cap P\) as
part of \(\partial D_\infty\). Then \(\lambda=\gamma_\infty+\gamma_0\) and
\[
  \partial D_\infty=\gamma_\infty+\alpha,\qquad
  \partial D_0=\gamma_0-\alpha .
\]

\begin{figure}[!htb]
\centering
\begin{tikzpicture}[line cap=round,line join=round,
    every node/.style={font=\small},
    flow/.style={postaction={decorate},decoration={markings,
      mark=at position .5 with {\arrow{Stealth[length=4.5pt,width=3.8pt]}}}},
    rim/.style={line width=.75pt,flow},
    edgearrow/.style={-{Stealth[length=3.6pt,width=3pt]},line width=.55pt},
    endpoint/.style={font=\scriptsize,inner sep=2pt}]
  \definecolor{capink}{HTML}{993B33}
  \definecolor{midink}{HTML}{24577E}
  \coordinate (p1) at (-1.48,.63);
  \coordinate (p2) at (1.48,.63);
  \coordinate (p3) at (1.48,-.63);
  \coordinate (p4) at (-1.48,-.63);
  \def\toprim{(p1) .. controls (-1.45,1.79) and (1.45,1.79) .. (p2)}
  \def\rightrim{(p2) .. controls (1.59,.31) and (1.59,-.31) .. (p3)}
  \def\bottomrim{(p3) .. controls (1.45,-1.79) and (-1.45,-1.79) .. (p4)}
  \def\leftrim{(p4) .. controls (-1.59,-.31) and (-1.59,.31) .. (p1)}
  \fill[capink!15] \toprim -- cycle;
  \fill[midink!16] \rightrim -- \leftrim -- cycle;
  \fill[capink!15] \bottomrim -- cycle;
  \draw[capink,rim] \toprim;
  \draw[midink,rim] \rightrim;
  \draw[capink,rim] \bottomrim;
  \draw[midink,rim] \leftrim;
  \draw[line width=.8pt] (p1) -- (p2) (p3) -- (p4);
  \foreach \y/\dy/\sgn in {.63/.11/1,-.63/-.11/-1}{
    \draw[capink,edgearrow] ({.51+.29*\sgn},{\y+\dy})
      -- ({.51-.29*\sgn},{\y+\dy});
    \draw[midink,edgearrow] ({.51-.29*\sgn},{\y-\dy})
      -- ({.51+.29*\sgn},{\y-\dy});
  }
  \node[midink] at (-.68,.41) {\(\alpha_{12}\)};
  \node[midink] at (-.68,-.41) {\(\alpha_{34}\)};
  \node[midink] at (0,0) {\(D_\infty\subset H_\infty\)};
  \foreach \y in {1.07,-1.07}
    \node[capink] at (0,\y) {in \(H_0\)};
  \node[capink,above] at (0,1.55) {\(\gamma_0\)};
  \node[capink,below] at (0,-1.55) {\(\gamma_0\)};
  \node[midink,left] at (-1.63,0) {\(\gamma_\infty\)};
  \node[midink,right] at (1.63,0) {\(\gamma_\infty\)};
  \foreach \i/\anchor in {1/east,2/west,3/west,4/east}{
    \fill (p\i) circle[radius=1.1pt];
    \node[endpoint,anchor=\anchor] at (p\i) {\(\i\)};
  }
\end{tikzpicture}
\caption{A longitude disk \(D\) in \(X_{\mathrm{id}}\). In this example
the cut is \(\alpha=\alpha_{12}+\alpha_{34}\), and the two caps form
\(D_0\). Each point numbered \(i\) lies on \(\delta_i\).}
\label{fig:longitude-cut}
\end{figure}
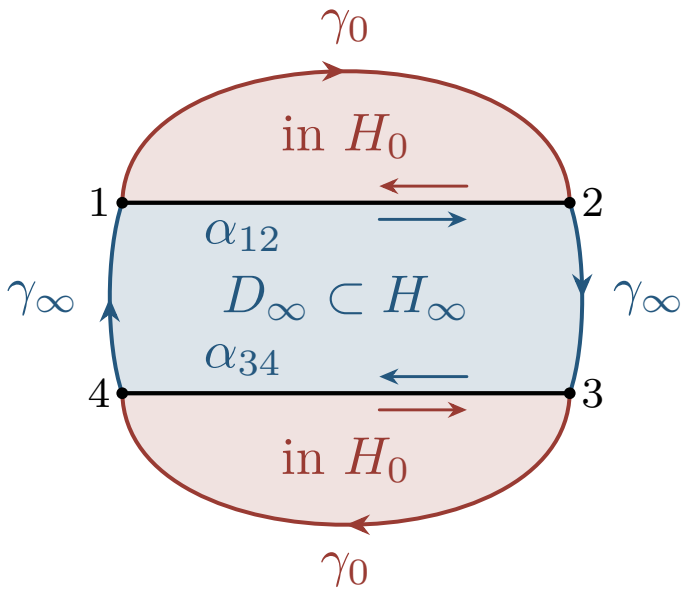

\begin{samepage}
On \(S\) the closed cycle \(\bar f_*(\partial D_0)\) is
\(\gamma_0-f_*\alpha\), since \(\bar f\) fixes \(U_0\). It is
homologous on \(S\) to \(\partial D_0\) by the Torelli hypothesis.
Its image in \(H_1(H_0;\Z)\) therefore vanishes, so it bounds an
integral \(2\)-chain \(C_f\) in \(H_0\).
\end{samepage}

In \(X_f\), equation~\eqref{eq:exterior} identifies the cut chain from
\(D_\infty\) with \(f_*\alpha\) on the \(H_0\) side. The boundary
of \(D_\infty+C_f\) is therefore \(\theta_f(\lambda)\).

The kernel of \(H_1(\partial X_f;\Z)\to H_1(X_f;\Z)\) is generated by
the preferred longitude. The class of \(\theta_f(\lambda)\) is
primitive, and its signed intersection with the positive meridian
agrees with that in the base marking. This fixes its sign and identifies
it with the oriented preferred longitude of \(K_f\).
\end{proof}

\subsection{Realization as \texorpdfstring{\(+1\)}{+1} surgery}
Cutting an oriented \(3\)-manifold \(Y\) along a closed oriented
separating surface \(S\subset Y\) gives two boundary copies of \(S\),
with induced orientations \(-S\) and \(S\). We write \(Y_{S,\eta}\) for
the result of identifying the point corresponding to \(p\) on the
\(-S\) copy with the point corresponding to \(\eta(p)\) on the \(S\) copy.

\begin{proposition}\label{prop:surgery}
The marked surface \(S\) admits a fixed embedding as a Heegaard
surface of \(S^3\) such that, for every \(f\in\Mod(P,\partial P)\)
with \(\bar f\in\mathcal I(S)\), there is an
orientation-preserving diffeomorphism
\begin{equation}\label{eq:surgery}
 (S^3)_{S,\bar f}\cong S^3_{+1}(K_f).
\end{equation}
\end{proposition}

\begin{proof}
We construct the Heegaard surface using \(+1\) surgery on the unknot
\(K_{\mathrm{id}}\). Set \(\gamma=\mu+\lambda\) on \(T\) and choose
a solid torus \(V\) with an orientation-reversing identification
\(h_\gamma:\partial V\to T\) taking its meridian to \(\gamma\).
Let \(C_\gamma\) be the union of \(V\) and \(H_\infty\) along the two
annuli \(U_\infty\) via \(h_\gamma\). The filled manifold then
decomposes along \(S=\partial H_0\) as
\[
  S^3_{+1}(K_{\mathrm{id}})=C_\gamma\cup_S H_0 .
\]

To see that \(C_\gamma\) is a genus-two handlebody, cut \(H_\infty\)
along a disk separating the two caps in \(B_\infty\) and disjoint from
their neighborhoods. The two resulting solid tori are exteriors of
trivial arcs. Each is a collar of its annulus in \(U_\infty\), so
attaching both to \(V\) gives a solid torus. Gluing back across the
separating disk adds one \(1\)-handle.

Fix an oriented identification \(S^3_{+1}(K_{\mathrm{id}})\cong S^3\).
The common boundary \(S=\partial H_0\) of the two handlebodies is now
our fixed Heegaard surface in \(S^3\). Let \(j_\gamma:S\to\partial C_\gamma\)
send each point to the point identified with it in this splitting.
Thus \(j_\gamma(\iota_0(y))=\iota_\infty(y)\) on \(P_0\) and
\(j_\gamma=h_\gamma^{-1}\) on \(U_0\).

Now suppose \(\bar f\in\mathcal I(S)\). Let \(X_f(\gamma)\) denote the
filling of \(X_f\) via \(\theta_f\circ h_\gamma\). By Lemma~\ref{lem:longitude},
this is \(S^3_{+1}(K_f)\).
The annular markings are fixed, so the two handlebodies are still
\(C_\gamma\) and \(H_0\). On the four-holed sphere,
\eqref{eq:exterior} identifies \(\iota_\infty(y)\) with \(\iota_0(f(y))\).
On \(U_0\) the gluing agrees with the base gluing and \(\bar f\) is
the identity. Thus
\[
  X_f(\gamma)\cong (C_\gamma\sqcup H_0)\big/
  \bigl(j_\gamma(p)\sim\bar f(p),\ p\in S\bigr).
\]
In the boundary markings this pairs \(p\) on the \(-S\) copy with
\(\bar f(p)\) on the \(S\) copy, as required for \((S^3)_{S,\bar f}\).
\end{proof}

We take \(d(S^3)=0\). Let \(\sigma_f=\sigma(K_f)\) be the signature of
\(K_f\), with the convention that the right-handed trefoil has signature
\(-2\). Every \(K_f\) is a rational knot and hence alternating~\cite{KL}.
The \(+1\) surgery formula of Ozsv\'ath and Szab\'o~\cite[Corollary~1.5]{OS} therefore
gives, whenever \(\bar f\in\mathcal I(S)\),
\begin{equation}\label{eq:correction-signature}
 d\bigl((S^3)_{S,\bar f}\bigr)
 =2\min\!\left\{0,\left\lfloor\frac{\sigma_f}{4}\right\rfloor\right\}.
\end{equation}
This formula holds with both \(\Z\) and \(\mathbb F_2\) coefficients,
and we write \(d\) for the correction term in either case.

\section{The Torelli subgroup supported on the four-holed sphere}\label{sec:subgroup}

Proposition~\ref{prop:surgery} applies whenever the extension of \(f\)
acts trivially on \(H_1(S;\Z)\). We give a criterion for this in terms
of a word for \(f\) on \(P\). The extensions that satisfy the criterion
form a free group of countably infinite rank, with a basis of separating twists.

\subsection{The extension homomorphism}
The extension \(f\mapsto\bar f\) is a homomorphism from
\(\Mod(P,\partial P)\) to \(\Mod(S)\). Its image consists of the mapping
classes supported on \(P_0=\iota_0(P)\). Recall that both maps and
isotopies on \(P\) fix \(\partial P\) pointwise. For \(1\le i\le 4\),
write \(T_{\delta_i}\) for the Dehn twist about a curve in the interior
of \(P\) parallel to \(\delta_i\).

\begin{lemma}\label{lem:extension-kernel}
Every \(f\in\Mod(P,\partial P)\) has a unique expression
\begin{equation}\label{eq:relative-normal-form}
 f=T_{\delta_1}^{r_1}T_{\delta_2}^{r_2}T_{\delta_3}^{r_3}T_{\delta_4}^{r_4}\,w(A,B),
\end{equation}
where \(r_i\in\Z\) and \(w\) is a freely reduced word in the twists
\(A=T_a^{-1}\) and \(B=T_b^{-1}\) defined in Section~\ref{subsec:marked-bridge-sphere}.
The kernel of \(f\mapsto\bar f\) is
\[
 \langle T_{\delta_1}T_{\delta_2}^{-1},\,T_{\delta_3}T_{\delta_4}^{-1}\rangle\cong\Z^2 .
\]
\end{lemma}

\begin{proof}
Capping the four boundary circles with marked disks gives a surjection
onto the pure mapping class group of the four-marked sphere. Its kernel
is free abelian on \(T_{\delta_1},\ldots,T_{\delta_4}\)
\cite[Theorem~3.18 and Proposition~3.19]{FM}. These twists are central
because every mapping class fixes each boundary circle.

Forgetting point \(1\) gives the Birman exact sequence \cite[\S4.2.4]{FM}
\begin{multline*}
 1\longrightarrow \pi_1(S^2\setminus\{2,3,4\},1)
 \xrightarrow{\operatorname{Push}_1} \operatorname{PMod}(S^2,\{1,2,3,4\})\\
 \xrightarrow{\operatorname{Forget}_1} \operatorname{PMod}(S^2,\{2,3,4\})
 \longrightarrow 1 .
\end{multline*}
Since \(\operatorname{PMod}(S^2,\{2,3,4\})=1\), \(\operatorname{Push}_1\)
is an isomorphism. It sends the standard free generators around \(4\) and
\(2\) to the capped images of \(A\) and \(B\), up to inversion.
This free basis and the capping kernel give the unique expression~\eqref{eq:relative-normal-form}.

For extension to \(S\), the complementary annuli pair \(\delta_1\)
with \(\delta_2\) and \(\delta_3\) with \(\delta_4\)
(Figure~\ref{fig:surface}). Twists at the two ends of each annulus
therefore have the same extension. By \cite[Theorem~3.18]{FM},
\(T_{\delta_1}T_{\delta_2}^{-1}\) and \(T_{\delta_3}T_{\delta_4}^{-1}\)
generate the kernel.
\end{proof}

\subsection{A free basis for the supported subgroup}
Let \(\exp_A(w)\) denote the total exponent of \(A\) in \(w\), and set
\[
 B_k=A^kBA^{-k}\in\Mod(P,\partial P),\qquad k\in\Z .
\]

\begin{proposition}\label{prop:supported-torelli}
For \(f\) as in~\eqref{eq:relative-normal-form},
\begin{equation}\label{eq:torelli-criterion}
 \bar f\in\mathcal I(S)
 \quad\Longleftrightarrow\quad
 r_1+r_2=0,\qquad r_3+r_4=0,\qquad \exp_A(w)=0 .
\end{equation}
The subgroup of \(\mathcal I(S)\) supported on \(P_0\) is freely
generated by \(\{\overline{B_k}\mid k\in\Z\}\).
Each generator is a twist about the separating curve \(\iota_0(A^k(b))\).
\end{proposition}

\begin{proof}
Orient the \(\delta_i\) as boundary circles of \(P\). In \(H_1(S;\Z)\)
the two annuli give
\[
 x=[\iota_0(\delta_1)]=-[\iota_0(\delta_2)],\qquad
 y=[\iota_0(\delta_4)]=-[\iota_0(\delta_3)] .
\]
A loop crossing the first annulus once and returning through \(P_0\)
is dual to \(x\) and misses the core of the second annulus. The analogous
loop for the second annulus is dual to \(y\), so \(x\) and \(y\) are
independent.

Next we describe the curves \(\iota_0(a)\) and \(\iota_0(b)\) on \(S\).
The pair of pants bounded by \(a,\delta_1,\delta_4\)
shows that \(\iota_0(a)\) can be oriented to represent \(x+y\).
Each side of \(b\) in \(P\) is completed by one annulus to a one-holed
torus, so \(\iota_0(b)\) separates \(S\). Since \(\iota_0\) reverses
orientation, the extensions of \(A=T_a^{-1}\) and \(B=T_b^{-1}\)
are \(T_{\iota_0(a)}\) and \(T_{\iota_0(b)}\) on \(S\), respectively.

The Dehn twist formula~\cite[\mbox{Proposition~6.3}]{FM} gives, for an
oriented simple closed curve \(c\subset S\),
\[
 (T_c^k)_*(u)=u+k(u\cdot[c])[c],\qquad u\in H_1(S;\Z),\quad k\in\Z,
\]
where \(\cdot\) denotes algebraic intersection. Since \(\iota_0(b)\) is
separating, \(\bar B\in\mathcal I(S)\). Put \(m=\exp_A(w)\). Then
\(w(\bar A,\bar B)\) acts on homology as \(\bar A^m\).

Take a class \(z\) with \(z\cdot x=1\) and \(z\cdot y=0\). Since
\([\iota_0(a)]=x+y\), the action of \(\bar A^m\) sends \(z\) to
\(z+m(x+y)\). The extended twists at \(\delta_1,\delta_2\) are about curves
of class \(\pm x\), so they add only multiples of \(x\). Since
\(x\cdot y=y\cdot y=0\), the class \(z+m(x+y)\) has zero intersection
with \(y\), and adding a multiple of \(x\) preserves this. Thus the
extended twists at \(\delta_3,\delta_4\), whose curves represent \(\pm y\),
fix the class, and
\[
 \bar f_*(z)-z\in m(x+y)+\Z x .
\]
The coefficient of \(y\) is therefore \(m\), which must vanish if
\(\bar f\) is Torelli.

With \(m=0\), the homology action of \(\bar f\) is that of
the extension of \(T_{\delta_1}^{\,r_1+r_2}T_{\delta_4}^{\,r_3+r_4}\).
Testing on the two dual classes shows that the action
is trivial exactly when both sums vanish. This proves~\eqref{eq:torelli-criterion}.

Lemma~\ref{lem:extension-kernel} gives \(\bar f=\overline{w(A,B)}\)
when both boundary sums vanish, and shows that the extension is
injective on \(\langle A,B\rangle\). It remains to find a free basis for the subgroup
of \(\langle A,B\rangle\) consisting of words with \(\exp_A(w)=0\).
Read such a word from left to right. At each block \(B^e\), record
\(B_k^e\), where \(k\) is the total exponent of \(A\) read so far.
The identity \(A^kB^e=B_k^e A^k\)
shows that the recorded blocks multiply to \(w\), since the final
exponent of \(A\) is zero.

Conversely, take a nonempty reduced product
\(B_{k_1}^{e_1}\cdots B_{k_t}^{e_t}\), with \(e_i\ne0\) for
\(1\le i\le t\) and \(k_i\ne k_{i+1}\) for \(1\le i<t\). It expands as
\begin{equation}\label{eq:basis-expansion}
 B_{k_1}^{e_1}\cdots B_{k_t}^{e_t}
 = A^{k_1}B^{e_1}
   \left(\prod_{i=2}^{t} A^{k_i-k_{i-1}}B^{e_i}\right) A^{-k_t}.
\end{equation}
Every intervening power of \(A\) is nonzero, so all the \(B\)-blocks
survive free reduction. This proves freeness.
\end{proof}

\section{Knot signatures along cyclic orbits}\label{sec:signatures}

Let \(w\) be the reduced word in \(A,B\) associated to
\(f\in\Mod(P,\partial P)\) by~\eqref{eq:relative-normal-form}. We first
compute \(\sigma_f\) from \(w\). The cyclically reduced word then gives
the common difference of the signatures along the positive powers of
\(f\). When \(\bar f\) is Torelli, these calculations determine the
correction terms by~\eqref{eq:correction-signature}.

\subsection{The signature of a word}
Group consecutive letters of \(w\) that use the same generator into
maximal blocks \(A^a\) or \(B^b\). Let \(L(w)\) be the sum of the signs of the
block exponents, with \(L(1)=0\). Form \(w_0\) by deleting the initial
block if it is a power of \(B\) and the final block if it is a power of
\(A\). For example,
\[
 w=B^2A^2B^{-3}A^{-2}B^{-1}A^3,\qquad w_0=A^2B^{-3}A^{-2}B^{-1}.
\]
Here \(L(w)=1+1-1-1-1+1=0\) and \(L(w_0)=1-1-1-1=-2\).

A terminal \(A^a\) acts first and fixes \(\infty\). An initial \(B^b\)
acts last and sends \(p/q\) to \(p/(q-2bp)\) by~\eqref{eq:twist-actions}.
The numerator stays fixed and the denominators are congruent modulo
\(p\), so the numerator closures are isotopic by Schubert's
classification~\cite[Theorem~2]{KL}. Thus \(K_f=N(w(\infty))\) is
isotopic to \(N(w_0(\infty))\).

\begin{proposition}\label{prop:word-signature}
For every \(f\in\Mod(P,\partial P)\), the knot \(K_f\) has signature
\(\sigma_f=L(w_0)\).
\end{proposition}

\begin{proof}
If \(w_0\) is empty, then \(N(w_0(\infty))=N(\infty)\) is the unknot
and the formula follows.

Otherwise write \(w_0=A^{a_1}B^{b_1}\cdots A^{a_\ell}B^{b_\ell}\).
Since \(B^b(r)=1/(-2b+1/r)\), applying the blocks from right to
left gives
\[
 w_0(\infty)=[2a_1,-2b_1,\ldots,2a_\ell,-2b_\ell]_+ .
\]
Here \([c]_+=c\) and \([c_1,\ldots,c_m]_+=c_1+1/[c_2,\ldots,c_m]_+\)
for \(m>1\).

\begin{samepage}
For \(c_1,\ldots,c_{2\ell}\in 2\Z\setminus\{0\}\), the all-even case of
Curtis and Longo's signature formula~\cite[\S~3.1 and Proposition~3.3]{CL}
gives, in our conventions,
\begin{equation}\label{eq:even-signature}
 \sigma\bigl(N([c_1,\ldots,c_{2\ell}]_+)\bigr)
    =\sum_{j=1}^{2\ell}(-1)^{j-1}\operatorname{sgn}(c_j).
\end{equation}
\end{samepage}
Substituting \(c_{2i-1}=2a_i\) and \(c_{2i}=-2b_i\) gives
\[
 \sigma_f=\sum_{i=1}^{\ell}\bigl(\operatorname{sgn}(a_i)+\operatorname{sgn}(b_i)\bigr)
 =L(w_0).\qedhere
\]
\end{proof}

For a Torelli extension, write the capped word in the free basis of
Section~\ref{sec:subgroup} as
\(w=B_{k_1}^{e_1}\cdots B_{k_t}^{e_t}\), with \(e_i\ne0\) and
consecutive indices distinct. If \(t\ge1\), substituting
\eqref{eq:basis-expansion} into Proposition~\ref{prop:word-signature}
gives
\begin{equation}\label{eq:basis-signature}
 \sigma_f=
 \sum_{i=2}^{t}\bigl(\operatorname{sgn}(k_i-k_{i-1})
                         +\operatorname{sgn}(e_i)\bigr)
 +\begin{cases}
   \operatorname{sgn}(k_1)+\operatorname{sgn}(e_1),& k_1\ne0,\\
   0,& k_1=0 .
  \end{cases}
\end{equation}
The terminal \(A^{-k_t}\) fixes \(\infty\). When \(k_1=0\), the word
starts with \(B^{e_1}\), so this block is deleted as well.

\subsection{Signatures of powers}
A freely reduced word is \emph{cyclically reduced} if it remains freely
reduced when read around a circle. To cyclically reduce \(w\), repeatedly
delete its first and last letters whenever they are inverses. Denote the
resulting word by \(v\).

If both generators occur in \(v\), group adjacent letters of the same
generator into maximal blocks on the circle, including across the join
between the last and first letters. If the block exponents are
\(e_1,\ldots,e_t\), set \(s(f)=\sum_{i=1}^t\operatorname{sgn}(e_i)\).
If \(v\) is empty or a power of one generator, set \(s(f)=0\).

For example, let \(w=BABAB^{-1}\). Deleting the outer \(B\) and
\(B^{-1}\) gives \(v=ABA\). On the circle the two \(A\)'s join to form
\(A^2\), so the blocks are \(A^2\) and \(B\), giving \(s(f)=1+1=2\).

\begin{proposition}\label{prop:signature-powers}
For every \(f\in\Mod(P,\partial P)\) and \(n\ge1\),
\begin{align}
 \sigma_{f^n}    &=\sigma_f+(n-1)s(f),\label{eq:positive-signatures}\\
 \sigma_{f^{-n}} &=\sigma_{f^{-1}}-(n-1)s(f).\label{eq:negative-signatures}
\end{align}
In particular \(s(f)=\sigma_{f^2}-\sigma_f\).
\end{proposition}

\begin{proof}
The case \(w=1\) is immediate. Otherwise write \(w=hvh^{-1}\), where
\(v\) is the cyclically reduced word above. Appending a copy of \(v\) to
\(v^n\) adds \(L(v)\), minus the common sign if the blocks at the join
merge. When both generators occur, reading \(v\) around a circle makes
the same merge. For a power of one generator, \(L(v^n)\) is constant.
Thus \(L(v^{n+1})-L(v^n)=s(f)\).

The reduced word for \(w^n\) is \(hv^nh^{-1}\). The first and last letters
of \(v^n\) and of \(hv^nh^{-1}\) stay fixed as \(n\) varies, so the joins
with \(h,h^{-1}\) and the deletions in Proposition~\ref{prop:word-signature}
change \(L(v^n)\) by a total independent of \(n\). Therefore
\(\sigma_{f^{n+1}}-\sigma_{f^n}=s(f)\), proving~\eqref{eq:positive-signatures}.
Inversion reverses the cyclic order of the blocks and negates
their exponents, so \(s(f^{-1})=-s(f)\). Applying
\eqref{eq:positive-signatures} to \(f^{-1}\) gives~\eqref{eq:negative-signatures}.
\end{proof}

\subsection{Correction terms on a cyclic subgroup}
Fix \(f\) with \(\bar f\in\mathcal I(S)\) and set
\[
 Y_n=(S^3)_{S,\bar f^{\,n}}\cong S^3_{+1}(K_{f^n}),\qquad n\in\Z,
\]
using Proposition~\ref{prop:surgery}. In particular \(Y_0=S^3\).

\begin{theorem}\label{thm:cyclic-corrections}
For every \(n\ge1\), the correction terms are
\begin{align}
 d(Y_n)&=2\min\!\left\{0,\left\lfloor
     \frac{\sigma_f+(n-1)s(f)}{4}\right\rfloor\right\},\label{eq:positive-corrections}\\
 d(Y_{-n})&=2\min\!\left\{0,\left\lfloor
     \frac{\sigma_{f^{-1}}-(n-1)s(f)}{4}\right\rfloor\right\}.\label{eq:negative-corrections}
\end{align}
For \(n\ge1\) we have
\[
 \begin{array}{@{}r@{\quad\Longrightarrow\quad}l@{\qquad}l@{}}
 s(f)=0 & d(Y_n)=d(Y_1), & d(Y_{-n})=d(Y_{-1}),\\[2pt]
 s(f)<0 & \lvert d(Y_n)-ns(f)/2\rvert\le2, & d(Y_{-n})=0,\\[2pt]
 s(f)>0 & d(Y_n)=0, & \lvert d(Y_{-n})+ns(f)/2\rvert\le2.
 \end{array}
\]
Consequently, \(\{d(Y_n)\mid n\in\Z\}\) is bounded if and only if
\(s(f)=0\), equivalently \(\sigma_{f^2}=\sigma_f\).
\end{theorem}

\begin{proof}
The two formulas follow by substituting Proposition~\ref{prop:signature-powers}
into~\eqref{eq:correction-signature}. It remains to bound the error in
the linear term.

We first compare \(L(w)\) with \(s(f)\). For two reduced words \(u,v\),
\[
 \lvert L(uv)-L(u)-L(v)\rvert\le1 .
\]
Indeed, mutually inverse blocks at the join cancel in pairs with
opposite signs. At most one pair of remaining blocks combines to
give a nonzero power of the same generator, changing the sum by at
most one. It follows that \(\lvert L(w^n)-nL(w)\rvert\le n-1\).
Proposition~\ref{prop:word-signature} computes \(\sigma_{f^n}\) by
deleting at most two end blocks from the reduced word for \(w^n\), so
\[
 \bigl|L(w^n)-\sigma_{f^n}\bigr|\le 2.
\]
Equation~\eqref{eq:positive-signatures} gives \(\sigma_{f^n}/n\to s(f)\),
so \(L(w^n)/n\to s(f)\) as well. Taking the limit in
\(\lvert L(w^n)/n-L(w)\rvert\le (n-1)/n\) yields
\(\lvert L(w)-s(f)\rvert\le1\).

Trimming \(w\) therefore gives \(\lvert\sigma_f-s(f)\rvert\le3\), and
parity improves this to \(2\). Both \(\sigma_f\) and \(s(f)\) are even. For \(\sigma_f=L(w_0)\), a
nonempty \(w_0\) starts with an \(A\)-block and ends with a \(B\)-block,
so its alternating blocks contribute an even number of terms \(\pm1\).
For \(s(f)\), the blocks alternate around the circle when both generators
occur, again giving an even number of terms \(\pm1\). The empty \(w_0\)
and the cyclic words with at most one generator give zero in their
respective sums. Since \(\sigma_f-s(f)\) is even,
\(\lvert\sigma_f-s(f)\rvert\le2\).
Applying this bound to \(f^{-1}\) gives
\(\lvert\sigma_{f^{-1}}+s(f)\rvert\le2\). Consequently
\[
 \lvert\sigma_{f^n}-ns(f)\rvert\le2,\qquad
 \lvert\sigma_{f^{-n}}+ns(f)\rvert\le2 .
\]

Finally we pass to correction terms. For \(n\ne0\), the evenness of
\(\sigma_{f^n}\) gives
\(\bigl|2\lfloor\sigma_{f^n}/4\rfloor-\sigma_{f^n}/2\bigr|\le1\).
Taking minima with zero preserves the error bound, giving
\[
 \bigl|d(Y_n)-\min\{0,ns(f)/2\}\bigr|
 \le 1+\tfrac12\bigl|\sigma_{f^n}-ns(f)\bigr|\le2.
\]
If \(ns(f)>0\), then \(\sigma_{f^n}\ge ns(f)-2\ge0\), so \(d(Y_n)=0\).
For \(s(f)=0\), \eqref{eq:positive-corrections} and
\eqref{eq:negative-corrections} are constant in \(n\).
\end{proof}

The error bound in the case \(s(f)<0\) is attained for every \(n\ge1\).
Take \(f=B_{-1}^{-1}B_{-2}^{-1}B_{-3}^{-1}=(A^{-1}B^{-1})^3A^3\), so
\(\bar f\in\mathcal I(S)\) by Proposition~\ref{prop:supported-torelli}.
Deleting the terminal \(A^3\) leaves six blocks with exponent \(-1\), so
\(\sigma_f=-6\). Cyclic reduction gives \(v=B^{-1}(A^{-1}B^{-1})^2A^2\),
with five negative blocks and one positive block on the circle, so
\(s(f)=-4\). Hence \(\sigma_{f^n}=-4n-2\) and
\(d(Y_n)=-2n-2=ns(f)/2-2\) for every \(n\ge1\). Replacing \(f\) by
\(f^{-1}\) gives equality in the case \(s(f)>0\).

\begin{samepage}
\begin{corollary}\label{cor:genus-two-orbit}
For \(F=A^{-1}B^{-1}AB^{-1}\), put \(\phi=\bar F^2\). For every
\(n\ge1\),
\[
 \begin{aligned}
 d\bigl((S^3)_{S,\phi^n}\bigr)&=-2n,\\
 d\bigl((S^3)_{S,\phi^{-n}}\bigr)&=0 .
 \end{aligned}
\]
Thus the cyclic subgroup \(\langle\phi\rangle\subset\mathcal I(S)\)
is a counterexample to the boundedness conjecture of Afton, Kuzbary,
and Lidman \cite[Conjecture~1.10]{AKL}.
\end{corollary}
\end{samepage}

\begin{proof}
The identity \(F=(A^{-1}B^{-1}A)B^{-1}=B_{-1}^{-1}B_0^{-1}\) shows
that \(\bar F\) is a product of two negative separating twists.
The word \(F\) starts with \(A^{-1}\) and ends with \(B^{-1}\). Thus
all four blocks contribute to \(\sigma_F=s(F)=-2\).
The inverse word \(BA^{-1}BA\) reduces after the endpoint deletions
to \(A^{-1}B\), giving \(\sigma_{F^{-1}}=0\).
Consequently \(\sigma_{F^{2n}}=-4n\) and \(\sigma_{F^{-2n}}=4n-2\).
Equation~\eqref{eq:correction-signature} gives the two values above.
\end{proof}

\begin{remark}[The Johnson filtration]
The correction terms of Corollary~\ref{cor:genus-two-orbit} can be
realized in every term of the Johnson filtration \(\mathcal J_j(S)\).
Here \(\mathcal J_j(S)\) is the kernel of the natural map
\(\Mod(S)\to\operatorname{Out}(\pi/\Gamma_{j+1}\pi)\), where
\(\pi=\pi_1(S)\) and \(\Gamma_\bullet\pi\) is its lower central series,
with \(\Gamma_1\pi=\pi\). Thus \(\mathcal J_1(S)=\mathcal I(S)\).
To realize these correction terms, set \(h_0=A^{-1}\) and
\[
 h_{j+1}=[h_j,B^{-1}],\qquad g_j=[A^{-2}B^2,h_j],
 \qquad [u,v]=uvu^{-1}v^{-1}.
\]
Since \(\bar B\in\mathcal J_1(S)\) and each \(\mathcal J_j(S)\) is
normal in \(\Mod(S)\), we have \(\bar h_1\in\mathcal J_1(S)\).
The inclusion \([\mathcal J_j(S),\mathcal J_1(S)]\subseteq
\mathcal J_{j+1}(S)\)~\cite[\S3.1]{PS} then gives \(\bar h_j\in\mathcal J_j(S)\)
for \(j\ge1\), and normality gives \(\bar g_j\in\mathcal J_j(S)\).

The first and last blocks of \(h_1=A^{-1}B^{-1}AB\) are \(A^{-1}\)
and \(B\). These end blocks persist under the recursion, since writing
\(h_j=t_jB\) gives \(h_{j+1}=t_jB^{-1}t_j^{-1}B\) in reduced form.
In \(g_j\), the block sums of the four factors cancel in inverse pairs
before reduction. The only merger is \(B B^{-2}=B^{-1}\), so
\(L(g_j)=-1\). The word starts with \(A^{-2}\) and ends with \(A\).
Joining these blocks around the circle gives \(s(g_j)=-2\).
Both \(g_j\) and \(g_j^{-1}\) start with an \(A\)-block and end with a
positive \(A\)-block, so Proposition~\ref{prop:word-signature} gives
\(\sigma_{g_j}=L(g_j)-1=-2\) and
\(\sigma_{g_j^{-1}}=-L(g_j)-1=0\).

For integers \(j,p\ge1\), set \(f=g_j^p\) and
\(Y_n=(S^3)_{S,\bar f^{\,n}}\). Applying
Theorem~\ref{thm:cyclic-corrections} to the powers \(g_j^{\pm pn}\) gives
\[
  d(Y_n)=-2\lceil pn/2\rceil \qquad\text{and}\qquad d(Y_{-n})=0
  \qquad(n\ge1),
\]
so the positive powers have slope \(-p\). In particular, for every
\(j\ge1\), the class \(\bar g_j^{\,2}\in\mathcal J_j(S)\) realizes the
pair \((-2n,0)\) for all \(n\ge1\).
\end{remark}

\section{Sharp bounds for products of separating twists}\label{sec:sharp-bounds}

Corollary~\ref{cor:genus-two-orbit} realizes every negative even
correction term on the fixed genus-two splitting. Lidman, Miller, and
Pinz\'on-Caicedo~\cite[Theorem~1.9]{LMP} showed that a product of \(r\)
separating twists and bounding pair maps on a genus-\(g\) surface in an
integral homology sphere changes the correction term by at most a constant
\(C_{r,g}\). For any product \(\phi\) of \(r\) separating twists of either sign on \(S\), the
word-length bound of Afton, Kuzbary, and Lidman
\cite[Theorem~1.1]{AKL} gives \(\lvert d((S^3)_{S,\phi})\rvert\le 2r\).
Thus the general estimate forces \(r\ge m\) to realize \(-2m\).
Among products of \(r\) separating twists about curves in \(P_0\), the
minimum correction term is \(-2\lceil r/2\rceil\). Hence \(-2m\) first
occurs at length \(2m-1\) for every \(m\ge1\).

\begin{theorem}\label{thm:sharp-twist-bounds}
Let \(f\in\Mod(P,\partial P)\) be a product of \(r\ge1\) Dehn twists
or their inverses about curves in \(P\) whose images are essential
separating curves in \(S\). Then
\[
 |\sigma_f|\le 2r,\qquad
 -2\left\lceil\frac r2\right\rceil
 \le d\bigl((S^3)_{S,\bar f}\bigr)\le 0 .
\]
For every \(r\), a single product attains the signature bound and the
lower bound on the correction term simultaneously.
\end{theorem}

\begin{proof}
The capped word of each factor is conjugate to \(B\) or \(B^{-1}\).
Indeed, cutting \(P\) along a twisting curve \(c\) gives two pairs of
pants. Since \(\iota_0(c)\) separates \(S\), each complementary
annulus has both ends on the same pair of pants. Thus \(c\) separates
\(\delta_1,\delta_2\) from \(\delta_3,\delta_4\), just as \(b\) does
(Figure~\ref{fig:surface}). Matching the corresponding pairs of pants
along their labeled boundaries gives a homeomorphism of \(P\) fixing
\(\partial P\) pointwise and taking \(b\) to \(c\).

Let \(w\) be the capped word of \(f\). Each factor contributes
\(L(hB^e h^{-1})=e\), where \(e=\pm1\). Each of the \(r-1\) joins
changes the sum by at most one, by the product estimate in the proof
of Theorem~\ref{thm:cyclic-corrections}. Trimming \(w\) removes at most
two blocks, so Proposition~\ref{prop:word-signature} gives
\[
 |\sigma_f|\le |L(w)|+2\le r+(r-1)+2=2r+1 .
\]
Since a knot signature is even, \(|\sigma_f|\le2r\).
The twists extend to separating twists or their inverses on \(S\), so
\(\bar f\in\mathcal I(S)\) and~\eqref{eq:correction-signature} gives
the bounds on the correction term.

For sharpness, take the first \(r\) twists in the sequence
\(B_{-1}^{-1},B_{-2}^{-1},\ldots\). Their curves separate \(S\)
by Proposition~\ref{prop:supported-torelli}. Since \(B_k=A^kBA^{-k}\),
their product is
\[
 w_r=B_{-1}^{-1}\cdots B_{-r}^{-1}
     =(A^{-1}B^{-1})^r A^r .
\]
Deleting the terminal \(A^r\) leaves \(2r\) blocks, each with exponent
\(-1\). Thus \(\sigma_{w_r}=-2r\), and~\eqref{eq:correction-signature}
gives \(d\bigl((S^3)_{S,\overline{w_r}}\bigr)=-2\lceil r/2\rceil\).
The upper endpoint \(0\) is attained by \(B^r\), whose trimmed word is empty.
\end{proof}

In particular, \(w_{2m-1}\) realizes \(-2m\). Any such product realizing
this value satisfies \(m\le\lceil r/2\rceil\), hence \(r\ge2m-1\).

\section{A correction-term homomorphism in genus four}\label{sec:homomorphism}

Let \(\mathcal K_g\) denote the Johnson kernel of a closed genus-\(g\)
surface, the subgroup generated by Dehn twists about separating curves.
Afton, Kuzbary, and Lidman ask whether the correction term of Torelli
surgery restricts to a group homomorphism on some subgroup of
\(\mathcal K_g\) \cite[Remark~1.14]{AKL}. The zero homomorphism already
occurs on \(\langle\bar B\rangle\subset\mathcal K_2\). Indeed,
\(\iota_0(b)\) bounds a disk in \(H_0\) separating the two caps, so
\(\bar B\) extends over \(H_0\) and \((S^3)_{S,\bar B^{\,n}}\cong S^3\)
for every \(n\). Taking the connected sum of the genus-two splitting of
Corollary~\ref{cor:genus-two-orbit} with its mirror gives an infinite
cyclic subgroup on which the correction term is injective.

\begin{corollary}\label{cor:genus-four-homomorphism}
There exist a genus-four Heegaard surface \(\Sigma\subset S^3\) and
a class \(\Phi\in\mathcal K_4\) such that
\[
 d\bigl((S^3)_{\Sigma,\Phi^n}\bigr)=-2n \qquad(n\in\Z).
\]
In particular, the map \(\eta\mapsto d\bigl((S^3)_{\Sigma,\eta}\bigr)\)
restricts to an isomorphism \(\langle\Phi\rangle\to 2\Z\).
\end{corollary}

\begin{proof}
Take \(\phi=\bar F^2\) from Corollary~\ref{cor:genus-two-orbit} and write
\(Y_n=(S^3)_{S,\phi^n}\).
Reversing both orientations gives the mirror splitting \((-S^3,-S)\).
Since \(-S=\partial(-H_0)\), regluing still maps the \(C_\gamma\) side
to the \(H_0\) side, and only the ambient orientation changes. Hence
\[
 (-S^3)_{-S,\phi^{-n}}\cong -Y_{-n}.
\]

Take the connected sum of the two splittings along a small ball centered
in \(\operatorname{int}U_0\) and its mirror image. The result is a
genus-four Heegaard surface
\[
 \Sigma=S\#(-S)\subset S^3\#(-S^3)\cong S^3,
\]
oriented as the boundary of \(H_0\natural(-H_0)\).

The twists representing \(\phi\) are supported in \(P_0\), away from the
ball. Define \(\Phi\) to be \(\phi\) on the first summand, \(\phi^{-1}\)
on the second, and the identity on the connecting annulus. Each twisting
curve still separates \(\Sigma\), since the other summand lies on one
side of it. Thus \(\Phi\in\mathcal K_4\).

The gluing by \(\Phi^n\) is the identity on the connecting annulus.
Cutting along the connected-sum sphere after surgery therefore gives
the punctured surgery manifolds of the two summands. For every \(n\in\Z\)
we obtain an oriented diffeomorphism
\begin{equation}\label{eq:mirror-sum}
 (S^3)_{\Sigma,\Phi^n}\cong Y_n\#(-Y_{-n}).
\end{equation}
The correction term is additive under connected sum and changes sign
under orientation reversal \cite[Proposition~4.2 and Theorem~4.3]{OSabs}.
Corollary~\ref{cor:genus-two-orbit} and \(d(Y_0)=0\) give
\(d(Y_n)=\min\{0,-2n\}\) for all \(n\in\Z\). Thus
\[
 d\bigl((S^3)_{\Sigma,\Phi^n}\bigr)
 =d(Y_n)-d(Y_{-n})=\min\{0,-2n\}-\min\{0,2n\}=-2n.
\]
The values distinguish all powers of
\(\Phi\), and \(n\mapsto-2n\) identifies the resulting cyclic group
with \(2\Z\).
\end{proof}

\begin{remark}[Local insertion]
Let \(Q\subset Y\) be a closed connected separating oriented surface in
an integral homology sphere. Form \(S_Q=Q\#S\subset Y\#S^3\cong Y\)
using a disk in \(S\) disjoint from \(P_0\) and matching the two sides
as above.

For \(f\in\Mod(P,\partial P)\) with \(\bar f\in\mathcal I(S)\),
the representative of \(\bar f\) from Section~\ref{sec:surgery} is supported
in \(P_0\), so it fixes the connected-sum disk. Extending it by the identity
over the punctured \(Q\)-summand gives \(\bar f_Q\in\Mod(S_Q)\). Its action on
\(H_1(Q)\oplus H_1(S)\cong H_1(S_Q)\) is \(\mathrm{id}\oplus\bar f_*\),
so \(\bar f_Q\in\mathcal I(S_Q)\).

Cutting along the connected-sum sphere as in~\eqref{eq:mirror-sum} gives
\[
 Y_{S_Q,\bar f_Q^{\,n}}\cong Y\#(S^3)_{S,\bar f^{\,n}} .
\]
Additivity of the correction term gives
\[
 d\bigl(Y_{S_Q,\bar f_Q^{\,n}}\bigr)-d(Y)
 =d\bigl((S^3)_{S,\bar f^{\,n}}\bigr)
 \qquad(n\in\Z).
\]
Thus Theorem~\ref{thm:cyclic-corrections} determines the entire orbit
relative to \(d(Y)\).

By Waldhausen's theorem~\cite[Theorem~3.1]{Waldhausen},
the genus-two Heegaard splitting \((S^3,S)\) is standard.
Hence, if \(Q\) is a Heegaard surface for \(Y\), then \(S_Q=Q\#S\) is a
double stabilization~of~\(Q\).
\end{remark}

\begin{samepage}

\end{samepage}

\end{document}